\documentclass[11pt,reqno]{amsart}
\usepackage[margin=1in]{geometry}
\usepackage[T1]{fontenc}
\usepackage{lmodern}
\usepackage[stretch=10,shrink=10]{microtype}
\usepackage{amssymb,mathtools}
\usepackage{array,booktabs}

\usepackage{tikz}
\usetikzlibrary{arrows.meta,decorations.markings}
\usepackage{xcolor}
\definecolor{linkblue}{RGB}{24,74,140}
\definecolor{citegreen}{RGB}{28,110,72}
\usepackage[colorlinks=true,linkcolor=linkblue,citecolor=citegreen,urlcolor=linkblue]{hyperref}
\hypersetup{pdfauthor={Jiwan Jung},pdftitle={Cohen--Lenstra statistics for determinantal 2-hypertrees}}

\DeclareRobustCommand{\nd}{\nobreakdash--}

\newtheorem{thm}{Theorem}[section]
\newtheorem{prop}[thm]{Proposition}
\newtheorem{lem}[thm]{Lemma}

\newtheorem{mainthm}{Theorem}

\newtheorem{maincor}[mainthm]{Corollary}

\theoremstyle{definition}
\newtheorem{example}[thm]{Example}
\theoremstyle{remark}
\newtheorem{remark}[thm]{Remark}

\newcommand{\Z}{\mathbb Z}
\newcommand{\Q}{\mathbb Q}
\newcommand{\R}{\mathbb R}
\newcommand{\F}{\mathbb F}
\newcommand{\E}{\mathbb E}
\newcommand{\Prob}{\mathbb P}
\newcommand{\one}{\mathbf 1}
\DeclareMathOperator{\Sur}{Sur}
\DeclareMathOperator{\Hom}{Hom}
\DeclareMathOperator{\Aut}{Aut}
\DeclareMathOperator{\Tr}{Tr}
\DeclareMathOperator{\supp}{supp}
\DeclareMathOperator{\diag}{diag}
\DeclareMathOperator{\Unif}{Unif}
\newcommand{\op}{\mathrm{op}}
\newcommand{\TV}{\mathrm{TV}}
\newcommand{\HS}{\mathrm{HS}}
\newcommand{\Law}{\mathcal L}
\newcommand{\detZ}{\det\nolimits_Z}
\numberwithin{equation}{section}

\title[Cohen--Lenstra statistics for determinantal 2-hypertrees]{Cohen--Lenstra statistics for determinantal \(2\)-hypertrees}
\author{Jiwan Jung}
\address{Department of Mathematics, Pohang University of Science and Technology,\newline Pohang 37673, Republic of Korea}
\email{guinipig123@postech.ac.kr}
\date{}

\begin{document}
\begin{abstract}
We settle the conjecture of Kahle and Newman for every odd prime~\(p\), establishing the Cohen\nd Lenstra limit law for the \(p\)-primary first homology of determinantal \(2\)-hypertrees. More generally, we determine when adjoining \(u\) triangles yields the Cohen\nd Lenstra law with parameter~\(u\) and when their boundary classes are jointly equidistributed given the hypertree.
\end{abstract}
\maketitle

\section{Introduction}
A \emph{\(2\)\nobreakdash-hypertree} is a rationally acyclic \(2\)-dimensional simplicial complex with complete \(1\)-skeleton. Lyons's determinantal measure~\cite{Lyons} extends the uniform spanning tree law to higher dimensions. In dimension two, a sample \(T_n\) from it on \([n]\) satisfies
\begin{equation}\label{eq:measure}
 \Prob(T_n=T)=\frac{|H_1(T;\Z)|^2}{n^{\binom{n-2}{2}}},
\end{equation}
where Kalai's enumeration formula~\cite[Theorem~1]{Kalai} gives the normalizing constant.

In simulations of the Linial\nd Meshulam process, Kahle, Lutz, Newman, and Parsons recorded the largest torsion subgroup of \(H_1\) in each run and observed that the empirical distributions of its primary components match the Cohen\nd Lenstra distribution~\cite{CL}, weighting each finite abelian \(p\)\nobreakdash-group~\(G\) by \(|\Aut(G)|^{-1}\), and conjectured the same limit for uniform \(2\)-hypertrees~\cite[Conjectures~2 and~5]{KLNP}. Kahle and Newman conjectured that the determinantal measure~\eqref{eq:measure} likewise exhibits Cohen\nd Lenstra statistics at every prime~\cite[\S6]{KN}. In a sequence of papers, M\'esz\'aros disproved the conjecture at \(p=2\)~\cite{M2}, established coboundary expansion for unions of determinantal hypertrees~\cite{Mexpand}, introduced dense cochain graphons~\cite{Mgraph}, and ruled out fixed small-support cocycles with high probability~\cite{Msmall}, leaving the conjecture open at odd primes.

We settle the conjecture for every odd prime~\(p\). More generally, let \(\Sigma=(\sigma_1,\ldots,\sigma_u)\) be an ordered tuple of oriented triangles and \(T_n^{(u)}:=T_n\cup\{\sigma_1,\ldots,\sigma_u\}\). Then
\[
 H_1(T_n^{(u)};\Z_p)\simeq H_1(T_n;\Z_p)/\langle x_1,\ldots,x_u\rangle,
\]
where \(x_i\) is the class of \(\partial\sigma_i\) in \(H_1(T_n;\Z_p)\). Write \(B_\Sigma=[\,\partial\sigma_1\ \cdots\ \partial\sigma_u\,]\).

\begin{mainthm}\label{thm:main}
Fix an odd prime~\(p\) and an integer \(u\ge0\), and let \(\Sigma\) be a random ordered \(u\)-tuple of oriented triangles, asymptotically independent of \(T_n\) in total variation.
\begin{enumerate}
\item\label{itm:quotient-law} The limiting law
\[
\lim_{n\to\infty}\Prob\bigl(H_1(T_n^{(u)};\Z_p)\simeq G\bigr)=\frac{1}{|G|^u|\Aut(G)|}\prod_{j=u+1}^{\infty}(1-p^{-j})
\]
holds for every finite abelian \(p\)\nobreakdash-group~\(G\) if and only if \(\Prob(\operatorname{rank}_{\F_p}B_\Sigma=u)\to1\).
\item\label{itm:boundary-law} The conditional law of the boundary classes satisfies
\[
\E\,d_{\TV}\!\left(\Law(x_1,\ldots,x_u\mid T_n),\Unif\bigl(H_1(T_n;\Z_p)\bigr)^{\otimes u}\right)\longrightarrow0
\]
if and only if \(\Prob(\operatorname{rank}_{\F_p}(B_\Sigma-B_{\Sigma'})=u)\to1\), where \(\Sigma'\) is an independent copy of \(\Sigma\).
\end{enumerate}
\end{mainthm}

At \(u=0\), the rank condition in Theorem~\ref{thm:main}\ref{itm:quotient-law} is vacuous and the limit is the one conjectured by Kahle and Newman. For a single deterministic triangle,~\ref{itm:quotient-law} holds and~\ref{itm:boundary-law} fails. For \(u\ge1\), draw distinct missing faces successively with probabilities proportional to deterministic weights \(w_{n,\sigma}\ge0\), drawing uniformly once the remaining weights vanish. Orient each face by vertex order.

\begin{maincor}\label{cor:weighted}
For this sampling rule, Theorem~\ref{thm:main}\ref{itm:boundary-law} holds if and only if \(\max_\sigma\Prob(\sigma\in T_n^{(u)}\setminus T_n)\to0\). Under this condition~\ref{itm:quotient-law} also holds. Uniform sampling satisfies both conclusions.
\end{maincor}

In the integral cycle basis \(\partial[ijn]\), \(i<j<n\), the boundary matrix \(A_{T_n}\) is square of size \(r=\binom{n-1}{2}\). Writing \(B_\Sigma\) in this basis gives the presentation
\[
 \Z_p^{r+u}\xrightarrow{\ A\ }\Z_p^r\longrightarrow H_1(T_n^{(u)};\Z_p)\longrightarrow 0,
 \qquad A=[A_{T_n}\mid B_\Sigma].
\]
The weight of \(T\) is \(|\det A_T|^2\). With the columns of \(A_{T_n}\) ordered uniformly, each entry is nonzero with probability \((n-2)/\binom n3\sim3/r\), well below the \((\log r)/r\) universality threshold for \(r\times r\) matrices with independent entries~\cite[Proposition~2.1]{NW},~\cite[Theorem~1.5(a)]{JLY}; related sparse matrix models appear in~\cite{Mmodel,LY,KLY}.

Wood proved the parameter-\(u\) Cohen\nd Lenstra cokernel limit for \(r\times(r+u)\) matrices over \(\Z_p\) with independent \(\varepsilon\)-balanced entries~\cite[Theorem~1.3]{Wood}. For a Haar matrix over \(\Z_p\), the extra columns project to independent uniform elements of the initial cokernel, conditional on the square block. Part~\ref{itm:boundary-law} of Theorem~\ref{thm:main} characterizes when the boundary classes themselves have this conditional uniform law in the limit.

\subsection*{Strategy of the proof}
For \(k\) cycles independent modulo~\(p\), the expected number of surjections from \(H_1(T_n;\Z_p)\) onto a fixed finite abelian \(p\)-group~\(G\) killing all~\(k\) tends to \(|G|^{-k}\) (Proposition~\ref{prop:marked}). A surjection factors through the quotient precisely when it kills \(B_\Sigma\). The images of two independent boundary samples agree precisely when it kills \(B_\Sigma-B_{\Sigma'}\).

M\'esz\'aros's graphon bound~\cite{Mgraph} reduces the analysis of regular cochains to the equation \(W=W*W\). At such a graphon each character operator is a projection, and regularity forces every nontrivial one to vanish, leaving the constant graphon as the unique regular maximizer. A determinant expansion gives regular mass \(1+O_G(n^{-4})\), and averaging the prescribed cycles over vertex placements kills the nontrivial character terms in the limit.

For each nonregular surjection onto~\(G\), composition with a suitable quotient \(G\twoheadrightarrow\F_p\) gives a nonzero class of small support. At odd primes, each nonempty support component with nonsingular Gram matrix has at least two more edges than vertices. Each such support type contributes \(O(n^{-2})\) after summing over its vertex placements. A rooted-forest estimate shows that \(H^1(T_n;\F_p)\) contains a nonzero class of small support with probability \(O(n^{-2})\). Uniform moment bounds for \(|\Hom(H_1(T_n;\Z_p),\F_p)|\) then yield an \(o(1)\) contribution from nonregular surjections.

\section*{Acknowledgments}
The author was supported by the National Research Foundation of Korea (NRF) grant funded by the Korea government (MSIT) (No.~RS-2026-25508638). The author thanks Jungin Lee for sharing a preliminary manuscript on the Kahle\nd Newman conjecture and András Mészáros for reading an earlier version of this paper and for helpful correspondence.

\section*{Use of generative AI}
The author extended the preliminary manuscript generated using OpenAI's ChatGPT 6.2 Astra to the present setting, with its assistance in proof development. Google's Gemini 4 Neon and Anthropic's Claude Opus 5.5 were used for cross-checking and exposition. All mathematical claims and references were independently verified by the author, who takes full responsibility for the work.

OpenAI's ChatGPT 6.2 Astra was also used to develop the accompanying Lean 4 formalization: \url{https://github.com/jjw-guinipig/determinantal-hypertrees}.

\section{Preliminaries}\label{sec:prelim}
\phantomsection\label{nt:parameters}On \([n]=\{1,\ldots,n\}\), orient edges \(ij\) and triangles \([ijk]\) by increasing vertex order. Fix an odd prime~\(p\) and a finite abelian \(p\)\nobreakdash-group~\(G\) of order~\(q>1\); implicit constants may depend on \(p\) and \(G\) unless subscripted otherwise. Table~\ref{tab:notation} summarizes the notation used across \S\ref{sec:prelim}--\ref{sec:estimates}.

\subsection{Hypertrees}\label{sub:lattice}
For a \(2\)\nobreakdash-complex \(T\) with complete \(1\)\nobreakdash-skeleton on \([n]\) and triangle set \(F_2(T)\),
\begin{equation}\label{eq:homology-lattice}
 H_1(T;\Z)=Z_1(K_n;\Z)/\langle\partial\sigma:\sigma\in F_2(T)\rangle,
\end{equation}
and \(T\) is a \(2\)\nobreakdash-hypertree iff these boundaries form a basis of \(Z_1(K_n;\Q)\). Set
\[
 Z:=Z_1(K_n;\R),\qquad r:=\binom{n-1}{2}=\dim Z,
\]
since the cycles \(\partial[ijn]\) for \(i<j<n\) form an integral basis of \(Z_1(K_n;\Z)\); if \(T\) is a \(2\)\nobreakdash-hypertree, then \(|F_2(T)|=r\). In this basis, the boundary matrix of a \(2\)\nobreakdash-hypertree \(T\) is square of size \(r\) with determinant \(\pm|H_1(T;\Z)|\).

\begin{example}\label{ex:hypertrees}
The cone over \(K_{n-1}\) is a contractible \(2\)\nobreakdash-hypertree. Identifying antipodal boundary points in Figure~\ref{fig:hypertrees}(b) triangulates \(\R P^2\) on \(K_6\), whose ten boundaries have index~\(2\).
\end{example}

{\setlength{\intextsep}{5pt}
\begin{figure}[!ht]
\centering
\begin{tikzpicture}[scale=.55,vertex/.style={circle,fill=black,inner sep=1.5pt},edge/.style={draw=black!85,line width=.55pt},face/.style={fill=black!7},glue/.style={edge,line width=.85pt,postaction={decorate},decoration={markings,mark=at position .55 with {\arrow{>}}}}]
\begin{scope}[xshift=-3.5cm]
\coordinate (a) at (90:1.65); \coordinate (b) at (210:1.65); \coordinate (c) at (330:1.65); \coordinate (d) at (0,0);
\fill[face] (a)--(b)--(c)--cycle;
\draw[edge] (a)--(b)--(c)--cycle (a)--(d)--(b) (d)--(c);
\foreach \v/\pos/\lab in {a/above/1,b/below left/2,c/below right/3,d/right/4}{\node[vertex,label=\pos:{\scriptsize\(\lab\)}] at (\v) {};}
\node[align=center,font=\small] at (0,-2.75) {(a) Cone on \(K_3\)};
\end{scope}
\begin{scope}[xshift=2.7cm]
\foreach \i/\ang in {0/90,1/30,2/-30,3/-90,4/-150,5/150}{\coordinate (b\i) at (\ang:2.02);}
\coordinate (v4) at (30:.85); \coordinate (v5) at (-90:.85); \coordinate (v6) at (150:.85);
\fill[face] (b0)--(b1)--(b2)--(b3)--(b4)--(b5)--cycle;
\fill[black!13] (v4)--(v5)--(v6)--cycle;
\draw[edge] (v4)--(v5)--(v6)--cycle;
\draw[edge] (b0)--(v4)--(b1) (b2)--(v4) (b2)--(v5)--(b3) (b4)--(v5) (b4)--(v6)--(b5) (b0)--(v6);
\foreach \i/\j in {0/1,1/2,2/3,3/4,4/5,5/0}{\draw[glue] (b\i)--(b\j);}
\foreach \i/\pos/\lab in {0/above/1,1/above right/2,2/below right/3,3/right/1,4/below left/2,5/above left/3}{\node[vertex,label=\pos:{\scriptsize\(\lab\)}] at (b\i) {};}
\node[vertex,label=above left:{\scriptsize\(4\)}] at (v4) {};
\node[vertex,label=above:{\scriptsize\(5\)}] at (v5) {};
\node[vertex,label=above right:{\scriptsize\(6\)}] at (v6) {};
\node[align=center,font=\small] at (0,-2.75) {(b) Triangulation of \(\R P^2\)};
\end{scope}
\end{tikzpicture}
\caption{\(2\)-hypertrees with integral first homology \(0\) and \(\Z/2\Z\), respectively.}\label{fig:hypertrees}
\end{figure}
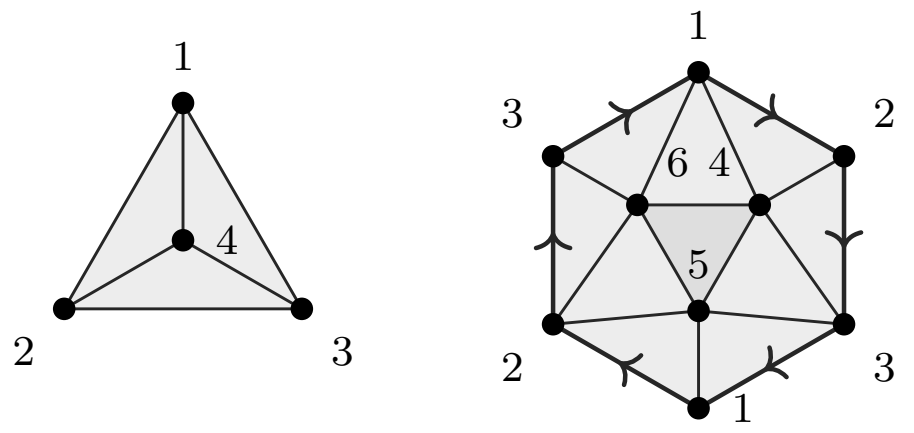}

\phantomsection\label{nt:boundary}Let \(\partial_1\colon C_1(K_n;\R)\to C_0(K_n;\R)\) and \(\partial_2\colon C_2(K_n;\R)\to C_1(K_n;\R)\) be the \(1\)- and \(2\)\nobreakdash-boundary matrices of the complete \(2\)\nobreakdash-skeleton on \([n]\), with column \([j]-[i]\) at \(ij\) and \([ij]+[jk]-[ik]\) at \([ijk]\). Write \(B_Y\) for the submatrix of \(\partial_2\) retaining the columns indexed by a face set \(Y\), and \(\detZ\) for the determinant restricted to \(Z=\ker\partial_1\).

\begin{prop}[cf.\ {\cite[proof of Lemma~3.2]{Mbound}}]\label{prop:det}
For any set \(Y\) of triangles of the complete \(2\)\nobreakdash-skeleton,
\begin{equation}\label{eq:det}
 \Prob(F_2(T_n)\subseteq Y)
 =\frac{\detZ(B_YB_Y^{\mathsf T})}{\detZ(\partial_2\partial_2^{\mathsf T})}
 =\detZ\bigl(n^{-1}B_YB_Y^{\mathsf T}\bigr).
\end{equation}
\end{prop}

Here the second equality uses Kalai's identity \(\partial_2\partial_2^{\mathsf T}+\partial_1^{\mathsf T}\partial_1=nI\), which restricts to \(nI\) on \(Z=\ker\partial_1\)~\cite[proof of Lemma~3]{Kalai}.

\subsection{Cochain graphons}\label{sub:graphon}
Following M\'esz\'aros~\cite{Mgraph}, a \emph{cochain graphon} is a tuple \(W=(W_g)_{g\in G}\) of measurable functions \(W_g\colon[0,1]^2\to[0,1]\) satisfying \(W_g(x,y)=W_{-g}(y,x)\) and \(\sum_g W_g\le1\) (\emph{normalized} if equality holds a.e.); modulo zero cut distance, these form a compact space. Define \phantomsection\label{nt:rate}
\begin{gather*}
 (W*W)_g(x,y):=\int_0^1\sum_{a\in G} W_a(x,t)W_{g-a}(t,y)\,dt,\\
 b(W):=\int_{[0,1]^2}\sum_{g\in G} W_g\log(W*W)_g,\qquad
 I(W):=\frac12\int_{[0,1]^2}\sum_{g\in G} W_g\log(qW_g),
\end{gather*}
with \(0\log0=0\) and \(I(W)=+\infty\) for non-normalized \(W\).

For a map \(f\colon[n]^2\to G\) with \(f_{ij}=-f_{ji}\), \phantomsection\label{nt:graphons}partitioning \([0,1]\) into \(n\) equal intervals \(I_1,\ldots,I_n\) associates to \(f\) the step graphon \(W_f=(W_{f,g})_{g\in G}\), where \(W_{f,g}\) equals \(\one_{\{i\ne j,\ f_{ij}=g\}}\) on each block \(I_i\times I_j\). Write \(\E_f\) for expectation under independent uniform edge labels \((f_{ij})_{i<j}\) in~\(G\).

Call a triangle \(\sigma\) \emph{allowed} if \(\delta f(\sigma)=0\), and set \phantomsection\label{nt:allowed}
\[
 Y_f:=\{\sigma\text{ allowed}\},\qquad
 t_e:=|\{\sigma\in Y_f:e\subset\sigma\}|,\qquad
 P_n(f):=\Prob(F_2(T_n)\subseteq Y_f).
\]
On each off-diagonal block \(I_i\times I_j\), \((W_f*W_f)_{f_{ij}}=t_{ij}/n\).

\begin{prop}[cf.\ {\cite[Theorem~1 and Theorem~6(a)]{Mgraph}}]\label{prop:graphon}
For every closed set \(K\) of cochain graphons of \(G\) and bounded upper semicontinuous \(\Psi\),
\begin{align}
 \limsup_{n\to\infty} n^{-2}\log\E_f[\one_{\{W_f\in K\}}e^{n^2\Psi(W_f)}]
 &\le\sup_K(\Psi-I),\label{eq:laplace}\\
 \limsup_{n\to\infty} n^{-2}\log\E_f[\one_{\{W_f\in K\}}q^rP_n(f)]
 &\le\tfrac12\sup_K(\log q+b-2I).\label{eq:weighted-ldp}
\end{align}
Moreover, \(b\) is upper semicontinuous, and for normalized~\(W\),
\[
 \log q+b(W)-2I(W)\le0\qquad\text{with equality iff }W=W*W\text{ a.e.}
\]
\end{prop}
\begin{proof}
Unattributed citations in this proof refer to~\cite{Mgraph}. Theorem~6(a) immediately gives~\eqref{eq:laplace} by partitioning the range of~\(\Psi\). Following the proof of Theorem~1, set \(b_L:=\max(b,-L)\) for \(L>0\) (so \(b_L\in[-L,0]\)); then Lemma~17 gives
\begin{align*}
 \log(q^rP_n(f))
 &\le r\log q+(n-2)\log n+\tfrac12 n(n-2)b(W_f)\\
 &\le r\log q+(n-2)\log n+\tfrac12 n^2 b_L(W_f)+nL.
\end{align*}
Apply~\eqref{eq:laplace} with \(\Psi=b_L/2\) and let \(L\to\infty\). By Lemmas~21 and~44, the upper semicontinuous functions \(\log q+b_L-2I\) decrease to \(\log q+b-2I\) on compact~\(K\), so their suprema converge, giving~\eqref{eq:weighted-ldp}. For normalized \(W\), summing the convolution over \(g\) gives \(\sum_g(W*W)_g=1\) a.e. Gibbs's inequality now gives
\[
 2I(W)-\log q-b(W)=\int_{[0,1]^2}\sum_{g\in G}W_g\log\frac{W_g}{(W*W)_g}\ge0,
\]
with equality iff \(W=W*W\) a.e. (cf.\ the proof of Lemma~22).
\end{proof}

\subsection{Moments}\label{sub:cl}
The \emph{\(G\)-moment} of a random finite abelian \(p\)\nobreakdash-group \(X\) is \(\E|\Sur(X,G)|\).

\begin{prop}[{\cite[Theorem~3.1]{Wood}}]\label{prop:wood}
Let \(X_n\) and \(Y\) be random finite abelian \(p\)\nobreakdash-groups. If
\[
 \lim_{n\to\infty}\E|\Sur(X_n,G)|=\E|\Sur(Y,G)|\le\bigl|\textstyle\bigwedge^2G\bigr|
\]
for every finite abelian \(p\)\nobreakdash-group~\(G\), then \(\Prob(X_n\simeq H)\to\Prob(Y\simeq H)\) for every finite abelian \(p\)\nobreakdash-group~\(H\).
\end{prop}
\begin{proof}
Fix \(H\) and choose \(e\) such that \(p^e H=0\). Apply~\cite[Theorem~3.1]{Wood} with \(a=p^{e+1}\) and \(Y_n=Y\), observing that \(X/p^{e+1}X\simeq H\) if and only if \(X\simeq H\) for every finite abelian \(p\)\nobreakdash-group~\(X\).
\end{proof}

The parameter-\(u\) Cohen\nd Lenstra weights in Theorem~\ref{thm:main}\ref{itm:quotient-law} sum to~\(1\) and form a probability law whose \(G\)-moment equals \(|G|^{-u}\le 1\le|\bigwedge^2 G|\)~\cite[Lemma~3.2]{Wood}; matching these moments therefore yields weak convergence and tightness.

{\setlength{\intextsep}{6pt}
\begin{table}[!ht]\centering\footnotesize
\renewcommand{\arraystretch}{1.12}
\setlength{\heavyrulewidth}{.5pt}
\setlength{\lightrulewidth}{.25pt}
\begin{tabular}{@{}l@{\hspace{0.9em}}l@{\hspace{0.9em}}r@{}}
\toprule
\emph{Symbol} & \emph{Definition} & \emph{Page}\\
\midrule
\(q,\ r,\ Z\) & \(q=|G|>1\);\quad \(r=\binom{n-1}{2}\);\quad cycle space \(Z=Z_1(K_n;\R)\) & \pageref{nt:parameters}\\
\(\partial_1,\ \partial_2,\ B_Y\) & \(1\)- and \(2\)-boundary matrices on \([n]\);\quad columns of \(\partial_2\) in \(Y\) & \pageref{nt:boundary}\\
\(W_f,\ b,\ I,\ \E_f\) & Step graphon;\quad \(b(W)=\int\sum_g W_g\log(W*W)_g\);\quad entropy \(I(W)\);\quad uniform law & \pageref{nt:graphons}\\
\(Y_f,\ t_e,\ P_n(f)\) & Allowed triangles \(\{\delta f=0\}\);\quad \(|\{\sigma\in Y_f:e\subset\sigma\}|\);\quad \(\Prob(F_2(T_n)\subseteq Y_f)\) & \pageref{nt:allowed}\\
\midrule
\([f],\ M_n(\mathcal C)\) & Class of \(f\) in \(H^1(K_n;G)\);\quad class mass \(\sum_{[f]\in\mathcal C}P_n(f)\) & \pageref{nt:descent}\\
\(\mu_f,\ \mathcal R\) & Law of \(\delta f\) on a uniform triangle;\enskip regular classes \(\{\mu_f(H)\le1-\rho\ \text{for maximal }H<G\}\) & \pageref{nt:regular}\\
\(T_\chi,\ \omega\) & \((T_\chi)_{ij}=\chi(f_{ij})/n\) (\(i\ne j\)), \((T_\chi)_{ii}=0\);\quad \(\omega=\max_{\chi\ne1}\|T_\chi\|_{\op}\) & \pageref{nt:characters}\\
\(\mathrm{wt}(f)\) & Minimum support size \(\min_{g\in[f]}|\supp g|\) & \pageref{nt:support}\\
\midrule
\(\mathcal U,\ H_f,\ D_f(z)\) & \(\mathcal U=\{\omega\le\eta_0\}\);\enskip \(H_f=n^{-1}(qB_{Y_f}B_{Y_f}^{\mathsf T}-\partial_2\partial_2^{\mathsf T})\);\enskip \(D_f(z)=\det(I+zH_f)\) & \pageref{nt:poly}\\
\(S_f,\ Q_f\) & Support \(\supp f\);\quad support Gram matrix \(B_{Y_f}[S_f]B_{Y_f}[S_f]^{\mathsf T}\) & \pageref{nt:gram}\\
\(W_n(f),\ L_b(s)\) & \(n^{-|S_f|}\det Q_f\prod_{e\notin S_f}\frac{t_e+2}{n}\);\quad sum of \(W_b(f)\) on \([b]\) under~\eqref{eq:rowmin} & \pageref{nt:sum}\\
\bottomrule
\end{tabular}
\caption{Notation used across \S\ref{sec:prelim}--\ref{sec:estimates} (\(\rho,\eta_0>0\) fixed sufficiently small).}\label{tab:notation}
\end{table}}

\section{Fixed-cycle moments and main theorems}\label{sec:proofs}

\subsection{Fixed-cycle moments}\label{sub:regular}
By \(S_n\)-invariance, a fixed configuration of triangle boundaries may be placed on any vertices of \([n]\). We first compute the moment for a fixed configuration of cycles.

\begin{prop}\label{prop:marked}
Let \(z_1,\ldots,z_k\in Z_1(K_n;\Z)\) be cycles supported on a fixed finite set of vertices. If \(z_1,\ldots,z_k\) are linearly independent modulo~\(p\), then
\begin{equation}\label{eq:marked}
 \lim_{n\to\infty}\E\bigl|\{\phi\in\Sur(H_1(T_n;\Z_p),G):\phi(z_1)=\cdots=\phi(z_k)=0\}\bigr|
 =|G|^{-k}.
\end{equation}
\end{prop}

Viewing an antisymmetric map \(f\colon[n]^2\to G\) as a \(1\)-cochain on \(K_n\), we identify \(H^1(K_n;G)\) with \(\Hom(Z_1(K_n;\Z),G)\). A class \([f]\) descends to a map \(H_1(T_n;\Z_p)\to G\) iff \(F_2(T_n)\subseteq Y_f\), which occurs with probability \(P_n(f)\); independent uniform edge labels induce the uniform law on all \(q^r\) classes.

Call a class \([f]\in H^1(K_n;G)\) \emph{surjective} if the induced homomorphism \(Z_1(K_n;\Z)\to G\) is onto. Summing descent probabilities over surjective classes gives
\begin{equation}\label{eq:unified}
 \E\bigl|\{\phi\in\Sur(H_1(T_n;\Z_p),G):\phi(z_1)=\cdots=\phi(z_k)=0\}\bigr|
 =\sum_{\substack{[f]\ {\rm surjective}\\ f(z_1)=\cdots=f(z_k)=0}}P_n(f).
\end{equation}

For any class family \(\mathcal C\subseteq H^1(K_n;G)\), write \phantomsection\label{nt:descent}\(M_n(\mathcal C):=\sum_{[f]\in\mathcal C}P_n(f)\). \phantomsection\label{nt:laws}\label{nt:regular}\phantomsection\label{nt:characters}Let \(\mu_f\) be the law of \(\delta f\) on a uniformly chosen oriented triangle with either orientation chosen uniformly. For fixed \(\rho>0\) set
\[
 \mathcal R:=\bigl\{[f]:\mu_f(H)\le1-\rho\text{ for every maximal subgroup }H<G\bigr\},
\]
\[
 (T_\chi(f))_{ij}:=\frac{\chi(f_{ij})}{n}\quad(i\ne j),\qquad
 (T_\chi(f))_{ii}:=0,\qquad
 \omega(f):=\max_{\chi\ne1}\|T_\chi(f)\|_{\op},
\]
where \(\chi\) ranges over \(\widehat G\); if \(f'=f+\delta a\), then \(T_\chi(f')=D_\chi^*T_\chi(f)D_\chi\) for \(D_\chi:=\diag(\chi(a_i))\), so \(\omega\) depends only on~\([f]\). Classes in \(\mathcal R\) are called \emph{regular}~\cite[\S1]{Mexpand}; every regular class is surjective since triangle boundaries generate \(Z_1(K_n;\Z)\).

\begin{lem}\label{prop:dense}
For sufficiently small fixed \(\rho>0\), \(M_n(\mathcal R)=1+O_G(n^{-4})\), and for every \(\eta>0\) there exists \(c>0\) such that
\[
 \sum_{[f]\in\mathcal R:\,\omega(f)\ge\eta}P_n(f)\le e^{-cn^2}
\]
for all sufficiently large \(n\).
\end{lem}

\phantomsection\label{nt:support}For the minimum support size of a cochain class, set
\[
 \mathrm{wt}(f):=\min_{g\in[f]}|\supp g|\le\frac3n|\supp\delta f|,
\]
writing \(\mathrm{wt}(\phi):=\mathrm{wt}(f)\) when \([f]\) descends to \(\phi\); the inequality follows by averaging the star-of-\(v\) representative \(\delta f([ijv])\) over \(v\in[n]\)~\cite[Proposition~2.1]{MW}. Hence every nonregular surjective class projects onto \(\F_p\simeq G/H\) for some maximal subgroup \(H<G\) with minimum support at most \(\rho n^2\). While~\cite[Theorem~1(a)]{Msmall} shows that with high probability every nonisolated component of the support of every nonzero \(\F_p\)-cocycle has at least \(c\log n\) vertices, surjection moments require an expectation bound by support size.

\begin{lem}\label{lem:sparse}
For a nontrivial finite abelian group~\(G\) of odd order, there exist \(c,\;\rho_0>0\) such that
\[
 \sum_{[f]:\,\mathrm{wt}(f)=s}P_n(f)\ll_G \min\{1,(s/n)^2\}\,e^{-cs}\qquad(1\le s\le\rho_0 n^2).
\]
\end{lem}
The two estimates are proved in \S\ref{sec:estimates}. Applied to \(\F_p^k\), they bound both the probability of a nonzero small-support projection and the moments of \(|\Hom(H_1(T_n;\Z_p),\F_p)|\).

\begin{lem}\label{lem:scalar}
Let \(D:=|\Hom(H_1(T_n;\Z_p),\F_p)|\) and let \(L\) count its elements \(\phi\) with \(\mathrm{wt}(\phi)\le\rho n^2\), including zero. For every integer \(k\ge1\) and sufficiently small fixed \(\rho>0\),
\begin{equation}\label{eq:rankmom}
 \Prob(L>1)=O_{p,k}(n^{-2}),\qquad \|D\|_k=O_{p,k}(1).
\end{equation}
\end{lem}
\begin{proof}
Choose \(\rho>0\) small enough for Lemma~\ref{prop:dense} with target \(\F_p^k\) and for Lemma~\ref{lem:sparse} with target \(\F_p^k\) up to support size \(k\rho n^2\). Each tuple counted by \(L^k\) is a descending \(\F_p^k\)-valued class supported on the union of the \(k\) minimum supports, so Lemma~\ref{lem:sparse} gives
\[
 \Prob(L>1)\le\E(L^k-1)\ll_{p,k}n^{-2}\sum_{s\ge1}s^2e^{-cs}\ll_{p,k}n^{-2}.
\]
Among all \(D^k\) tuples in \(\Hom(H_1(T_n;\Z_p),\F_p)^k\), let \(R\) count the regular ones, so \(\E R=O_{p,k}(1)\) by Lemma~\ref{prop:dense}. For each nonregular tuple \((f_1,\ldots,f_k)\), some \(a\in\F_p^k\setminus\{0\}\) gives a combination \(\sum_i a_if_i\) counted by \(L\), which together with \(k-1\) coordinates determines the tuple. Hence
\[
 D^k\le R+(p^k-1)LD^{k-1}.
\]
Taking expectations, applying H\"older's inequality, and dividing by \(\|D\|_k^{k-1}\ge1\) gives
\[
 \|D\|_k\le\E R+(p^k-1)\|L\|_k=O_{p,k}(1).\qedhere
\]
\end{proof}

\begin{proof}[Proof of Proposition~\ref{prop:marked}]
By character orthogonality on \(G^k\),
\[
 \one_{\{f(z_1)=\cdots=f(z_k)=0\}}
 =q^{-k}\sum_{\chi_1,\ldots,\chi_k\in\widehat G}\prod_{j=1}^k\chi_j\bigl(f(z_j)\bigr).
\]
The trivial tuple \((\chi_1,\ldots,\chi_k)=(1,\ldots,1)\) contributes \(q^{-k}M_n(\mathcal R)\to q^{-k}\) on \(\mathcal R\) by Lemma~\ref{prop:dense}.

Now fix a nontrivial tuple \((\chi_1,\ldots,\chi_k)\) and set \(\Psi(f):=\prod_{j=1}^k\chi_j(f(z_j))\). Let \(V_0\) and \(E_0\) be the vertex and edge sets supporting \(z_1,\ldots,z_k\). Since \(z_1,\ldots,z_k\) are linearly independent modulo~\(p\) and \(G\) is a \(p\)\nobreakdash-group, the evaluation map \(G^{E_0}\to G^k\), \(f\mapsto(f(z_1),\ldots,f(z_k))\), is surjective. Thus \(\Psi\) is a nontrivial character of \(G^{E_0}\), so some edge \(ab\in E_0\) carries a nontrivial character factor~\(\chi\).

Let \(\overline\Psi(f)\) be the average of \(\Psi(f)\) over injections \(V_0\hookrightarrow[n]\). Replacing injections by independent uniform maps \(V_0\to[n]\) (taking edge factor \(1\) on coincident endpoints) alters \(\overline\Psi(f)\) by \(O_{V_0}(n^{-1})\). Conditional on the images of \(V_0\setminus\{a,b\}\), the factors off \(ab\) separate into unit-bounded functions of the images of \(a\) and \(b\); averaging against \(\chi(f_{ab})\) therefore yields a matrix coefficient of \(T_\chi(f)\) between vectors of norm at most~\(1\), up to diagonal error \(O(n^{-1})\), so
\[
 |\overline\Psi(f)|\le\omega(f)+O_{V_0}(n^{-1}).
\]
By \(S_n\)-invariance we may replace \(\Psi\) by \(\overline\Psi\) in the regular sum. Splitting at \(\omega(f)=\eta\) and applying Lemma~\ref{prop:dense} bounds its modulus by \((\eta+O_{V_0}(n^{-1}))M_n(\mathcal R)+e^{-c_\eta n^2}\). Let \(n\to\infty\), then \(\eta\downarrow0\).

A nonregular surjection forces \(L>1\), and \(|\Hom(H_1(T_n;\Z_p),G)|\le D^d\) for \(d=\log_p q\). For an integer \(k_0>d\) and sufficiently small \(\rho\), Lemma~\ref{lem:scalar} and H\"older's inequality bound the nonregular contribution by
\[
 \E\bigl[D^d\one_{\{L>1\}}\bigr]\le(\E D^{k_0})^{d/k_0}\Prob(L>1)^{1-d/k_0}=o(1).
\]
This proves~\eqref{eq:marked}. At \(k=0\), taking \(k_0\ge2d/\delta\) gives \(\E|\Sur(H_1(T_n;\Z_p),G)|=1+O_{G,\delta}(n^{-2+\delta})\) for \(0<\delta<1\). For \(G=\F_p\) the error is \(O_p(n^{-2})\), since there are at most \(L-1\) nonregular surjections and \(\E(L-1)=O_p(n^{-2})\) by the proof of Lemma~\ref{lem:scalar}.
\end{proof}

\subsection{Adjoining triangles}\label{sec:applications}
Set \(\nu_n:=\Law(\Sigma)\) and \(\delta_n:=\E\,d_{\TV}(\Law(\Sigma\mid T_n),\nu_n)\). Since \(\delta_n\to0\), replacing \(\Sigma\) by an independent draw from \(\nu_n\) changes both the law of \(H_1(T_n^{(u)};\Z_p)\) and the expectation in Theorem~\ref{thm:main}\ref{itm:boundary-law} by at most \(\delta_n\). We may therefore assume that \(T_n,\Sigma,\Sigma'\) are independent with \(\Sigma,\Sigma'\sim\nu_n\).

Throughout this subsection, ranks are over \(\F_p\). For any fixed \(u\)-tuple of cycles \(B\), Proposition~\ref{prop:marked} gives
\[
 \E\bigl|\{\phi\in\Sur(H_1(T_n;\Z_p),G):\phi(B)=0\}\bigr|=q^{-u}+o(1)
\]
whenever \(\operatorname{rank}B=u\); when \(G=\F_p\) and \(\operatorname{rank}B=m\le u\), applying Proposition~\ref{prop:marked} to \(m\) linearly independent columns of~\(B\) yields \(p^{-m}+o(1)\), with
\[
 p^{-\operatorname{rank}B}-p^{-u}\ge(p-1)p^{-u}\one_{\{\operatorname{rank}B<u\}}.
\]
Since \(\Sigma\) and \(\Sigma'\) involve at most \(6u\) vertices, there are only finitely many isomorphism types of \(B_\Sigma\) and \(B_\Sigma-B_{\Sigma'}\); by \(S_n\)-invariance of~\eqref{eq:measure}, the \(o(1)\) errors above are uniform over all patterns.

\begin{proof}[Proof of Theorem~\ref{thm:main}\ref{itm:quotient-law}]
A surjection \(\phi\colon H_1(T_n;\Z_p)\twoheadrightarrow G\) factors through \(H_1(T_n^{(u)};\Z_p)\) if and only if \(\phi(B_\Sigma)=0\). Conditioning on \(\Sigma\) and taking expectations over \(T_n\), if \(\Prob(\operatorname{rank}B_\Sigma=u)\to1\), then Proposition~\ref{prop:marked} and the uniform moment bound \(\E|\Sur(H_1(T_n;\Z_p),G)|=O_G(1)\) yield
\[
 \lim_{n\to\infty}\E|\Sur(H_1(T_n^{(u)};\Z_p),G)|=q^{-u}
\]
for every finite abelian \(p\)\nobreakdash-group~\(G\). By Proposition~\ref{prop:wood}, this establishes~\ref{itm:quotient-law}.

Conversely, suppose~\ref{itm:quotient-law} holds. For \(G=\F_p\), the surjection count \(|\Sur(H_1(T_n^{(u)};\Z_p),\F_p)|\) is bounded by \(D\), which is uniformly integrable by~\eqref{eq:rankmom}. Weak convergence therefore implies convergence of the \(\F_p\)-moment to \(p^{-u}\). On the other hand, conditioning on \(\Sigma\) gives
\[
 \E|\Sur(H_1(T_n^{(u)};\Z_p),\F_p)|=\E\,p^{-\operatorname{rank}B_\Sigma}+o(1),
\]
so \(\E(p^{-\operatorname{rank}B_\Sigma}-p^{-u})\to0\), which forces \(\Prob(\operatorname{rank}B_\Sigma<u)\to0\).
\end{proof}

\begin{proof}[Proof of Theorem~\ref{thm:main}\ref{itm:boundary-law}]
Set \(V_n\) and, for each \(\phi\in\Sur(H_1(T_n;\Z_p),G)\), \(\lambda_\phi\) by
\[
 V_n:=d_{\TV}\!\left(\Law(x_1,\ldots,x_u\mid T_n),\Unif\bigl(H_1(T_n;\Z_p)\bigr)^{\otimes u}\right),
 \qquad
 \lambda_\phi:=\Law\bigl((\phi(x_i))_{i=1}^u\mid T_n\bigr).
\]
For independent copies of the sampled tuple, \(\sum_y\lambda_\phi(y)^2=\Prob(\phi(B_\Sigma-B_{\Sigma'})=0\mid T_n)\). Subtracting \(q^{-u}\) gives \(\|\lambda_\phi-\Unif(G^u)\|_2^2\). Summing over \(\phi\) and applying Proposition~\ref{prop:marked} to the difference and to the empty tuple yields
\begin{equation}\label{eq:collision}
 \E\sum_{\phi\in\Sur(H_1(T_n;\Z_p),G)}\|\lambda_\phi-\Unif(G^u)\|_2^2
 \longrightarrow0
\end{equation}
whenever \(\Prob(\operatorname{rank}(B_\Sigma-B_{\Sigma'})=u)\to1\); unconditionally, at \(G=\F_p\) the left-hand side equals
\[
 \E\bigl(p^{-\operatorname{rank}(B_\Sigma-B_{\Sigma'})}-p^{-u}\bigr)+o(1).
\]

Under the full-rank condition, choose an isomorphism \(\phi\) on the event \(H_1(T_n;\Z_p)\simeq G\). There \(V_n^2\le(q^u/4)\|\lambda_\phi-\Unif(G^u)\|_2^2\) by Cauchy\nd Schwarz. Equation~\eqref{eq:collision} gives \(\E[V_n^2\one_{\{H_1(T_n;\Z_p)\simeq G\}}]\to0\) for each \(G\). Tightness from part~\ref{itm:quotient-law} at \(u=0\) and \(V_n\le1\) give \(\E V_n\to0\).

Conversely, if \(\E V_n\to0\), pushing forward by \(\phi\) gives \(\|\lambda_\phi-\Unif(\F_p^u)\|_2\le2V_n\) for \(G=\F_p\). There are at most \(D\) such surjections, so the left-hand side of~\eqref{eq:collision} is at most \(4\|D\|_2(\E V_n^4)^{1/2}\to0\) by~\eqref{eq:rankmom}. The preceding collision identity at \(G=\F_p\) now forces \(\Prob(\operatorname{rank}(B_\Sigma-B_{\Sigma'})<u)\to0\).
\end{proof}

Under the rank condition in~\ref{itm:boundary-law}, conditional on \(H_1(T_n;\Z_p)\simeq G\), the successive homology groups converge jointly in law to the successive quotients of~\(G\) by independent uniform elements.

\begin{proof}[Proof of Corollary~\ref{cor:weighted}]
Normalize the weights to sum to one, using uniform weights if all vanish. Order the positive-weight faces by independent exponential clocks of rates \(w_{n,\sigma}\), followed by a uniform ordering of the zero-weight faces. The first \(u\) faces give a tuple \(\widehat\Sigma\) independent of \(T_n\). Skipping faces in \(T_n\) gives \(\Sigma\). Since each face belongs to \(T_n\) with probability \(r/\binom n3=3/n\), a union bound gives \(\Prob(\Sigma\ne\widehat\Sigma)\le3u/n\) and hence \(\delta_n\le2\Prob(\Sigma\ne\widehat\Sigma)\le6u/n\).

Write \(w_{\max}=\max_\sigma w_{n,\sigma}\) and \(p_{\max}=\max_\sigma\Prob(\sigma\in T_n^{(u)}\setminus T_n)\). The first draw gives the lower bound below. For the upper bound, couple \(\widehat\Sigma\) to \(u\) independent weighted draws up to the first repetition, whose probability is at most \(\binom u2 w_{\max}\). Thus
\[
 (1-3/n)w_{\max}\le p_{\max}\le\bigl(u+\tbinom u2\bigr)w_{\max}+3u/n.
\]
If \(p_{\max}\to0\), then \(w_{\max}\to0\), so the two samples in the rank tests can be replaced by \(2u\) independent weighted draws with error \(o(1)\). Conditional on the other draws, a given triangle lies entirely on their vertices with probability at most \(\binom{6u-3}{3}w_{\max}\). With probability \(1-o(1)\), each triangle has a vertex belonging to no other triangle. An incident edge supplies a pivot for its column in both rank tests.

Conversely, some face \(\sigma\) and position \(j\) satisfy \(\Prob(\sigma_j=\sigma)\ge p_{\max}/u\). With probability at least \((p_{\max}/u)^2\), independent copies both draw \(\sigma\) at \(j\). The vertex-order orientation makes the \(j\)-th difference column zero on this event. Part~\ref{itm:boundary-law} forces \(p_{\max}\to0\).
\end{proof}

\section{Estimates}\label{sec:estimates}

\subsection{Regular classes}\label{sub:regularcalc}
For a cochain graphon \(W\) and \(\chi\in\widehat G\), the kernel \(\sum_g\chi(g)W_g\) defines a self-adjoint operator \(T_\chi(W)\) on \(L^2([0,1])\) extending \(T_\chi(f)\), with \(\omega(W):=\max_{\chi\ne1}\|T_\chi(W)\|_{\op}\) continuous in cut distance~\cite[Lemma~E.6]{Janson}. Write \(\langle A,B\rangle:=\int_{[0,1]^2}\sum_g A_g B_g\). Summing character products over ordered triples gives
\begin{equation}\label{eq:cube}
 \Tr T_\chi(f)^3=\frac{(n-1)(n-2)}{n^2}\widehat\mu_f(\chi),
 \qquad\widehat\mu_f(\chi):=\sum_{g\in G}\mu_f(g)\chi(g).
\end{equation}
For every \(\chi\ne1\), since \(\|T_\chi(f)\|_{\HS}\le1\), Fourier inversion yields
\[
 |\Tr T_\chi(f)^3|\le\|T_\chi(f)\|_{\op}\|T_\chi(f)\|_{\HS}^2\le\omega(f),
 \qquad
 d_{\TV}\bigl(\mu_f,\Unif(G)\bigr)\ll_G\omega(f),
\]
so \phantomsection\label{nt:poly}\(\mathcal U:=\{[f]:\omega(f)\le\eta_0\}\subseteq\mathcal R\) for sufficiently small fixed \(\eta_0,\rho>0\). Define
\[
 H_f:=n^{-1}\bigl(qB_{Y_f}B_{Y_f}^{\mathsf T}-\partial_2\partial_2^{\mathsf T}\bigr),\qquad
 D_f(z):=\det(I+zH_f),\qquad
 c_k:=[z^k]\E_f D_f(z),
\]
so \(c_0=1\). Since \(H_f\) vanishes on \(Z^\perp\) and has spectrum in \([-1,q-1]\) on \(Z\),~\eqref{eq:det} gives \(D_f(1)=q^rP_n(f)\) and
\begin{equation}\label{eq:weightpoly}
 M_n(\mathcal C)=\E_f[\one_{\{[f]\in\mathcal C\}}D_f(1)].
\end{equation}

\begin{lem}\label{lem:coeff}
For some \(\alpha>0\), \(\sum_{1\le k\le\alpha n^2}c_k=O_q(n^{-4})\).
\end{lem}

\begin{proof}
Cauchy\nd Binet gives
\[
 D_f(z)=\sum_Y(z/n)^{|Y|}\det(B_Y^{\mathsf T}B_Y)\prod_{\sigma\in Y}(q\one_{\{\delta f(\sigma)=0\}}-1).
\]
Let \(d(Y)\) count tuples \((\chi_\sigma)_{\sigma\in Y}\) of nontrivial characters with \(\prod_{\sigma\in Y}\chi_\sigma^{(\partial\sigma)_e}=1\) on every edge \(e\). Orthogonality gives
\begin{equation}\label{eq:coeff-expansion}
 c_k=n^{-k}\sum_{|Y|=k}\det(B_Y^{\mathsf T}B_Y)d(Y)\ge0.
\end{equation}
In any nonzero term, the columns are independent and every edge occurs at least twice. Both factors split over edge-connected components, and each term is at most \((3q/n)^k\) by Hadamard and \(d(Y)\le(q-1)^k\).

Let \(a_k\) be the contribution of connected families. For a contributing connected family on \(v\) vertices and \(\ell\) edges, \(2\ell\le3k\) and the \(k\) cycle columns are independent in the cycle space of the connected \(1\)-skeleton of the family (of dimension \(\ell-v+1\), so \(k\le\ell-v+1\)), whence
\[
 v-1\le\frac{k}{2},\qquad k\le\binom{v-1}{2}\le\frac{k(k-2)}{8},
\]
which forces \(k\ge10\). For any fixed \(k\ge10\), the \(O_k(n^v)\) vertex placements contribute \(O_{q,k}(n^{v-k})\), which is \(O_{q,k}(n^{-4})\) since \(v-k\le1-k/2\).

Every face in a contributing family has at least three neighbors in the face adjacency graph, which therefore has a spanning tree with at least \(k/4\) leaves~\cite[Theorem~2]{KW}. Delete a maximal set of leaves preserving all edges. By maximality, each retained original leaf contains an edge belonging to no other retained face. These edges are distinct and each lies in a deleted leaf, so the number of retained original leaves is at most three times the number deleted, leaving at least \(j=\lceil k/16\rceil\) deleted leaves while preserving connectivity and all edges (cf.~\cite[Lemma~1]{ALLM}).

The retained family has at most \(\binom n3(12n)^{k-j-1}\) choices (root face, rooted plane tree, and at most \(3n\) attachments per child). Their \(1\)-skeleton has at most \(3k\) edges and hence spans \(N=O(k^{3/2})\) triangles, leaving at most \(\binom Nj\le(eN/j)^j\le(C_0\sqrt{k})^j\) choices for the \(j\) deleted faces. Thus, for \(k\le n^2\),
\[
 a_k\le (3q/n)^k\binom n3(12n)^{k-j-1}(C_0\sqrt{k})^j
 \le n^2\bigl(C_q(k/n^2)^{1/32}\bigr)^k.
\]
Choose \(\alpha>0\) with \(C_q\alpha^{1/32}\le1/2\). For \(96\le k\le\alpha n^2\), the prefactor \(n^2\) and first \(96\) factors give \(O_q(k^3/n^4)\) and the rest at most \(2^{96-k}\), so \(\sum_{k\le\alpha n^2}a_k=O_q(n^{-4})\). Summing over unordered components yields
\[
 1+\sum_{1\le k\le\alpha n^2}c_k\le\exp\biggl(\sum_{1\le k\le\alpha n^2}a_k\biggr)=1+O_q(n^{-4}).\qedhere
\]
\end{proof}

\begin{proof}[Proof of Lemma~\ref{prop:dense}]
We rule out regular classes with \(\omega(f)\ge\eta\). Choose \(\gamma>0\) with \(1-\Re\chi(g)\ge\gamma\) whenever \(\chi(g)\ne1\). For \(\chi\ne1\), \(\ker\chi\) lies in a maximal subgroup of~\(G\), so \(\Re\widehat\mu_f(\chi)\le1-\gamma\rho\) on \(\mathcal R\); hence~\eqref{eq:cube} places graphons of regular classes with \(\omega(f)\ge\eta\) in
\[
 K=\{W:\omega(W)\ge\eta,\ \max_{\chi\ne1}\Tr T_\chi(W)^3\le1-\gamma\rho\}.
\]
Since \(|\Tr(A^3)-\Tr(B^3)|\le3\|A-B\|_{\op}\) for \(\|A\|_{\HS},\|B\|_{\HS}\le1\) and, after a common relabeling, cut convergence gives operator-norm convergence of each \(T_\chi\), the set \(K\) is closed, hence compact. At equality in Proposition~\ref{prop:graphon}, \(W=W*W\) yields \(T_\chi(W)^2=T_\chi(W*W)=T_\chi(W)\); by self-adjointness each \(T_\chi(W)\) is an orthogonal projection, and \(\omega\ge\eta\) produces a nonzero projection of cubic trace at least~\(1\), contradicting~\(K\). By compactness and upper semicontinuity, the supremum in~\eqref{eq:weighted-ldp} is strictly negative on \(K\), proving the exponential bound.

Next we bound \(|D_f(z)|\) on \(|z|=2\) inside \(\mathcal U\). Define
\[
 V:=q(W*W)-1,\qquad \Phi(W):=|\langle W,V\rangle|+\langle W,V^2\rangle
\]
(with coordinatewise square), which is cut-continuous~\cite[Lemmas~13 and~15]{Mgraph}. On block \(ij\), the diagonal entry of \(H_f\) is \(V_{f_{ij}}+2/n\), while \(O(n^3)\) off-diagonal entries are \(O_q(n^{-1})\), giving
\[
 \Tr H_f=\tfrac12 n^2\langle W_f,V\rangle+O_q(n),\qquad
 \Tr H_f^2=\tfrac12 n^2\langle W_f,V^2\rangle+O_q(n).
\]
Applying \(\log|1+zx|\le\Re(z)x+|z|^2x^2/2\) to the eigenvalues of \(H_f\) yields
\[
 \log\max_{|z|=2}|D_f(z)|\le n^2\Phi(W_f)+O_q(n).
\]

For normalized \(W\), put \(X=W-1/q\) and \(\omega=\omega(W)\), so \(V=q(X*X)\) and \(\langle W,V\rangle=\langle X,V\rangle\). Parseval, \(\|T^2\|_{\HS}\le\|T\|_{\op}\|T\|_{\HS}\), and Pinsker's inequality give
\[
 \|X*X\|_2\le\omega\|X\|_2,\qquad \omega^2\le q\|X\|_2^2,\qquad \|X\|_2^2\le4I(W).
\]
Hence \(\Phi\le4(q\omega+q^2\omega^2)I\) by Cauchy\nd Schwarz. Choose \(\eta_0\) so that \(\Phi\le I\) on \(\{\omega\le\eta_0\}\), while \(I\ge\eta_0^2/(4q)\) on \(\{\omega\ge\eta_0\}\). By~\eqref{eq:laplace}, there is \(\beta>0\) with
\[
 \E_f\bigl[\one_{\mathcal U}\max\nolimits_{|z|=2}|D_f(z)|\bigr]\le e^{o(n^2)},\qquad \E_f[\one_{\mathcal U^c}]\le e^{-\beta n^2}.
\]
Set \(m=\lfloor\alpha n^2\rfloor\). Because \(H_f\) has \(r\) eigenvalues in \([-1,q-1]\), \(|[z^k]D_f(z)|\le\binom rk(q-1)^k\) pointwise; bounding \(\mathcal U^c\) by this and the tail \(k>m\) on \(\mathcal U\) by Cauchy's estimate on \(|z|=2\) gives
\[
 \biggl|M_n(\mathcal U)-\sum_{k=0}^m c_k\biggr|
 \le e^{-\beta n^2}\sum_{k=0}^m\binom rk(q-1)^k+2^{-m}e^{o(n^2)}.
\]
For small fixed \(\alpha>0\), both terms decay exponentially in \(n^2\). Combining this with Lemma~\ref{lem:coeff} and the exponential bound at \(\eta=\eta_0\) yields \(M_n(\mathcal R)=1+O_G(n^{-4})\).
\end{proof}

\subsection{Small support}\label{sub:placements}
In this subsection, \(G\) may be any nontrivial finite abelian group of odd order. With \(S_f:=\supp f\) and \(s:=|S_f|\), set \phantomsection\label{nt:gram}
\[
 W_n(f):=n^{-s}\det Q_f\prod_{e\notin S_f}\frac{t_e+2}{n},
 \qquad Q_f:=B_{Y_f}[S_f]B_{Y_f}[S_f]^{\mathsf T}.
\]
A minimum-support representative satisfies
\begin{equation}\label{eq:rowmin}
 |\{j\ne i:f_{ij}=0\}|\ge|\{j\ne i:f_{ij}=c\}|\qquad(i\in[n],\ c\in G).
\end{equation}
Fix an integer \(M\ge8\), set \(b=\min(n,Ms)\), and \phantomsection\label{nt:sum}let \(L_b(s)\) sum \(W_b(f)\) over cochains on \([b]\) of support size \(s\) satisfying~\eqref{eq:rowmin}. Whenever \(n\ge M\) and \(1\le s\le\rho_0 n^2\) with \(\rho_0\le 1/(8q^2)\),
\begin{equation}\label{eq:placements}
 \sum_{[f]:\,\mathrm{wt}(f)=s}P_n(f)\ll_q (b/n)^2 e^{C_qs/M} L_b(s).
\end{equation}

\begin{proof}[Proof of~\eqref{eq:placements}]
Fix one member of each nonzero pair \(\{c,-c\}\) (\(q\) odd) and orient support edges accordingly, conjugating \(Q_f\) by signs. An allowed face meets \(S_f\) in \(0,2,\) or \(3\) edges; in the two-edge case, outgoing labels at the common vertex agree, giving a signed difference of coordinate vectors.

We claim that \(\det Q_f>0\) forces \(e\ge v+2\) on each nonempty component of \(S_f\) with \(v\) vertices and \(e\) edges, hence \(v\le s-2\) incident vertices overall. Suppose instead that some component has \(e-v+1\le2\). Let \(t\) be the number of three-edge allowed triangles (allowed triangles with all three edges in \(S_f\)) in this component; then \(t\le2\) since any three triangle boundaries are independent. If \(t=0\), its indicator lies in \(\ker Q_f\) (cf.~\cite[proof of Lemma~6]{Msmall}). Otherwise the union of these \(t\) three-edge allowed triangles has at least \(t+2\) vertices, each incident to at least two distinct outgoing labels.

Now split every vertex \(i\) according to its outgoing labels, replacing each support edge \(ij\) by the edge between \((i,f_{ij})\) and \((j,f_{ji})\). The resulting graph has at least \(v+t+2\) nonisolated vertices and \(e\le v+1\) edges, hence at least \(t+1\) connected components. Because each two-edge allowed face joins two edges with the same outgoing label at their common vertex, any vector constant on each split component annihilates all two-edge faces; the \(t\) remaining three-edge equations therefore leave a nonzero vector in \(\ker Q_f\).

Next, write \(C=B_{Y_f}B_{Y_f}^{\mathsf T}/n\), take orthonormal bases \(V,U\) of \(Z,Z^\perp\), and let \(P\) project outside \(S_f\). Factoring \(C+PUU^{\mathsf T}P\) via \([V,PU]\) with middle block \(V^{\mathsf T}CV\oplus I\) and applying Hadamard\nd Fischer (cf.~\cite[(18)--(19)]{Mmodel}) gives
\[
 P_n(f)\det(U^{\mathsf T}PU)^2=\det(C+PUU^{\mathsf T}P)\le W_n(f).
\]
Since \(UU^{\mathsf T}=\partial_1^{\mathsf T}\partial_1/n\), \(U^{\mathsf T}(I-P)U\) and the scaled support Laplacian \(L_{S_f}/n\) share the same nonzero eigenvalues. By~\eqref{eq:rowmin} and the adjacency norm bound \(\sqrt{2s}\),
\[
 \|L_{S_f}\|_{\op}\le(1-1/q)(n-1)+\sqrt{2s}\le (1-1/(2q))n.
\]
Since \(\Tr(L_{S_f}/n)=2s/n\) and \(-\log(1-x)\ll_q x\) on \([0,1-1/(2q)]\), we obtain \(P_n(f)\le e^{O_q(s/n)}W_n(f)\), proving~\eqref{eq:placements} when \(b=n\).

Suppose now that \(b=Ms<n\), so that \(s\le b/8<n/8\) and \(b\ge2s+1\). Adding isolated vertices preserves \(Q_f\). For \(e\notin S_f\), write \(\bar t_e:=n-2-t_e\le2s\) for the number of disallowed triangles on~\(e\). Each support edge lies in at least \(n-2s\) triangles containing no other support edge (each contributing \(2\) to \(\sum_{e\notin S_f}\bar t_e\)), whence
\[
 2s(n-2s)\le\sum_{e\notin S_f}\bar t_e\le2ns,\qquad \sum_{e\notin S_f}\bar t_e^2=O(ns^2).
\]
Expanding \(\sum_{e\notin S_f}\log(1-\bar t_e/n)\) gives
\[
 W_n(f)=n^{-s}\det Q_f\exp\bigl(-2s+O(s^2/n)\bigr),
\]
and likewise on \([b]\) (since \(s\le b/8\)). For each isomorphism type of labelled support on \(v\le s-2\) vertices, every placement on \([b]\) satisfies~\eqref{eq:rowmin} since \(b-1-s\ge s\). Using \(\prod_{j<v}(1-j/b)^{-1}=e^{O(v^2/b)}\), the weight ratio between \([n]\) and \([b]\) is at most
\[
 e^{O(s/M)}\binom nv\binom bv^{-1}(b/n)^s\le e^{O(s/M)}(b/n)^{s-v}\le e^{O(s/M)}(b/n)^2,
\]
and summing over types proves~\eqref{eq:placements}.
\end{proof}

\begin{remark}\label{rem:odd}
For the \(\F_2\)-cochain supported on a cyclically oriented pentagon, the five nonzero restricted boundary columns are \(\pm(e_i+e_{i+1})\), \(i\in\Z/5\Z\). Their determinant has absolute value \(2\), so \(\det Q_f=4\) even though \(s=v=5\). The placement factor \((b/n)^{s-v}\) in the proof of~\eqref{eq:placements} is then one. M\'esz\'aros uses vertex-disjoint pentagons to bound the tail of the \(2\)-rank from below~\cite[proof of Lemma~9 and Theorem~2]{M2}.
\end{remark}

The following forest estimate bounds the contribution to \(L_b(s)\) from vertices of low support degree.

\begin{lem}\label{lem:forest}
For every \(\varepsilon>0\), there is \(\delta>0\) such that, for large \(m\) and all \(a_{ij,c}\ge0\),
\[
 \sum_{g:\,\Delta(\supp g)\le\delta m}
 \frac{\det(Q_g+\diag_{ij\in\supp g}(a_{ij,g_{ij}}))}{(6m)^{|\supp g|}}
 \le\exp\Bigl(\varepsilon m+\frac1{2m}\sum_{i<j,\,c\ne0}a_{ij,c}\Bigr),
\]
where \(g\) ranges over cochains on \([m]\), \(\Delta\) denotes maximum degree, and \(g_{ij}\) is taken with \(i<j\).
\end{lem}
\begin{proof}
Orient \(S_g\) as in the proof of~\eqref{eq:placements}, with degrees \(d_i:=\deg_{S_g}(i)\) and counts \(c_e\) of triangles in \(S_g\) containing~\(e\). Joining incident support edges \(iu,iv\) with weight \(\lambda+\one_{g_{iu}=g_{iv}}\) (\(\lambda>0\)) gives a Laplacian \(L\) dominating two-edge faces, while Cauchy\nd Schwarz yields \(Q_g\le L+\diag(3c_e)\).
Expanding the determinant over marked subsets \(A\subseteq S_g\), each \(A\) contributes \(\prod_{e\in A}a_{e,g_e}\cdot\det Q_g[S',S']\) on \(S':=S_g\setminus A\).

Set \(K=L[S',S']+2\lambda I\), extending vectors by \(0\) on \(A\); for \(e=ij\in S'\),
\[
 x^{\mathsf T}Kx\ge\lambda\Bigl(2x_e^2+\sum_{e'\sim e}\bigl((x_e-x_{e'})^2+x_{e'}^2\bigr)\Bigr)
 \ge\tfrac\lambda2(d_i+d_j)x_e^2,
\]
so \((K^{-1})_{ee}\le2/(\lambda(d_i+d_j))\). For \(C=\diag(3c_e)_{e\in S'}\), the bound \(\det(K+C)\le\det K\exp(\Tr(K^{-1}C))\) gives
\[
 \det Q_g[S',S']\le\det K\exp\Bigl(\frac6\lambda\sum_{ij\in S'}\frac{c_{ij}}{d_i+d_j}\Bigr).
\]
Joining each \(e\in S'\) to an auxiliary root \(*\) with weight \(2\lambda\), the all-minors matrix-tree theorem~\cite{Chaiken} expresses \(\det K\) as a sum over forests rooted at \(A\cup\{*\}\).

Fix \(A\), its labels, a numbering of the \(k=|S'|\) unmarked positions, and a rooted forest on \(\{1,\ldots,k\}\cup A\cup\{*\}\). Expose the roots, then their descendants in breadth-first order. Restrict to sequences whose prefixes have maximum degree at most \(\delta m\). Every \(g\) in the sum satisfies this restriction.

Charge each support triangle meeting \(S'\) to its last exposed edge \(ij\). Before exposing \(ij\), let \(N_i\) and \(d'_i\) be the exposed neighbors and degree of~\(i\). Since \(d_u\ge d'_u\), the charge from \(ijw\) is at most \(2/d'_i+1/\max(d'_j,d'_w)\) in \(\sum_{uv\in S'}c_{uv}/(d_u+d_v)\). Set \(H_i(i)=0\) and \(H_i(j)=0\) if \(d'_i=0\). For \(j\ne i\) and \(d'_i>0\), set
\[
 H_i(j):=\frac{2|N_i\cap N_j|}{d'_i}+\sum_{w\in N_i\cap N_j}\frac1{\max(d'_j,d'_w)}.
\]
By symmetry the charge is at most \(\widetilde H_{ij}:=\min\{H_i(j),H_j(i)\}\). Since \(0\le H_i(j)\le3\), summation using \(1/\max(d'_j,d'_w)\le1/d'_w\), followed by convexity of \(x\mapsto e^{6x/\lambda}\) on \([0,3]\), gives the following bounds with \(\xi:=1+\delta(e^{18/\lambda}-1)\):
\begin{gather*}
 \sum_j|N_i\cap N_j|=\sum_{w\in N_i}d'_w\le d'_i\Delta,
 \qquad
 \sum_j H_i(j)\le 2\Delta+d'_i\le3\delta m,\\
 \sum_{j=1}^m e^{6H_i(j)/\lambda}\le m\xi,
 \qquad
 \sum_{i<j}e^{6\widetilde H_{ij}/\lambda}
 \le\frac12\sum_{i=1}^m\sum_{j\ne i}e^{6H_i(j)/\lambda}
 \le\frac{m^2\xi}{2}.
\end{gather*}

Uniformly in the exposed configuration, an ordinary child \(ij\) attaches at an endpoint~\(i\) of its parent, giving child weight at most \(\kappa m\xi\) (\(\kappa:=2(1+(q-1)\lambda)\)) via \(H_i(j)\); a child of~\(*\) has neither endpoint fixed, giving weight at most \(\lambda(q-1)m^2\xi=\theta\kappa m\xi\) (\(\theta:=m(q-1)\lambda/\kappa\)) via \(\widetilde H_{ij}\). Thus each abstract forest with \(r_*\) children of~\(*\) contributes at most \((\kappa m\xi)^k\theta^{r_*}\). Since each pair \((g,F)\) arises from \(k!\) numberings of~\(S'\), summing over parent maps on \(\{1,\ldots,k\}\) and dividing by \(k!\) gives
\[
 \sum_{\substack{g\text{ extending }A,\ |S'|=k\\ \Delta\le\delta m}}\det Q_g[S',S']
 \le \frac{(\kappa m\xi)^k(k+|A|+\theta)^k}{k!}\le(e\kappa m\xi)^k e^{|A|+\theta}.
\]
Choose \(\lambda\) with \(e\kappa<6\) and \(\theta/m<\varepsilon/2\), then \(\delta\) with \(e\kappa\xi<6\). Summing over \(k\) and then over marked sets \(A\) and their labels yields, for large \(m\) (since \(e/6<1/2\)),
\[
 \frac{e^\theta}{1-e\kappa\xi/6}\prod_{i<j}\Bigl(1+\frac e{6m}\sum_{c\ne0}a_{ij,c}\Bigr)
 \le \exp\Bigl(\varepsilon m+\frac1{2m}\sum_{i<j,\,c\ne0}a_{ij,c}\Bigr).\qedhere
\]
\end{proof}

\begin{proof}[Proof of Lemma~\ref{lem:sparse}]
Fix an integer \(M>\max\{8,16C_q\}\) in~\eqref{eq:placements}; we show \(L_b(s)\ll_q e^{-s/8}\). Take \(\varepsilon<1/(48M)\), \(\delta\) from Lemma~\ref{lem:forest}, and \(\tau>0\) with \(\varepsilon M+4\tau<1/48\) and \(2\tau\le\delta\), and set
\[
 \mathcal H:=\{i:\deg_{S_f}(i)>\tau b\},\qquad O:=[b]\setminus\mathcal H,\qquad h:=|\mathcal H|,\qquad m:=b-h.
\]
Take \(\rho_0\le\min\{\tau/12,1/(8q^2)\}\) and large \(b_0\ge1/(M\rho_0)\); for \(b\le b_0\), \(L_b(s)\le C(b_0)\) is absorbed into the implicit constant. For \(b>b_0\), \(s\le\rho_0 b^2\) holds both when \(b=n\) and when \(b=Ms\), giving \(h\le2s/(\tau b)\) and \(m\ge5b/6\).

Fix the vertices in \(\mathcal H\) and their incident labels. Then \(g:=f|_O\) has fixed support size \(t\). For \(u,v\in O\), let \(d_u=\deg_{S_g}(u)\), \(a_{uv,c}=|\{i\in\mathcal H:f_{iv}-f_{iu}=c\}|\), and \(B=\sum_{u<v,\,c\ne0}a_{uv,c}\). The principal block on \(S_g\) is
\[
 Q_f[S_g,S_g]=Q_g+\diag_{uv\in S_g}(a_{uv,g_{uv}}).
\]
Hadamard\nd Fischer and \(t_e\le t_e+2\) give
\[
 W_b(f)\le b^{-t}\det(Q_g+\diag(a_{uv,g_{uv}}))\prod_{e\notin S_g}\frac{t_e+2}{b}.
\]
Each \(uv\in S_g\) lies in at least \(m-d_u-d_v\) triangles of \(O\) with no other support edge, and at least \(B-ht\) unequal pairs lie off \(S_g\); hence
\[
 \sum_{e\in\binom O2\setminus S_g}\log\frac{t_e+2}{b}\le-2t-\frac Bb+\Bigl(\frac{3h}b+4\tau\Bigr)t.
\]
With \(\nu_i(c)=m^{-1}|\{u\in O:f_{iu}=c\}|\), we have \(t_{iu}+2\le m\nu_i(f_{iu})+h+d_u\), so \(\log(1+y)\le\sqrt y\) and Cauchy\nd Schwarz yield
\[
 \sum_{u\in O}\log\frac{t_{iu}+2}{b\nu_i(f_{iu})}
 \le \Bigl(\sum_u(h+d_u)\sum_u\frac1{m\nu_i(f_{iu})}\Bigr)^{1/2}
 \le \sqrt{q(mh+2t)}.
\]
Applying Lemma~\ref{lem:forest} (with \(\Delta(S_g)\le\delta m\), \(\log(6m/b)-2<-1/6\), and \(m/b-1/2\ge1/3\)) yields
\[
 \sum_g W_b(f)\le
 \biggl(\prod_{i\in\mathcal H,\,u\in O}\nu_i(f_{iu})\biggr)
 \exp\biggl(-\frac t6-\frac B{3m}+\varepsilon m+\Bigl(\frac{3h}b+4\tau\Bigr)t+h\sqrt{q(mh+2t)}\biggr).
\]

By definition of \(B\) and the minimality condition~\eqref{eq:rowmin},
\begin{gather*}
 2B=m^2\sum_{i\in\mathcal H}\Bigl(1-\sum_{c\in G}\nu_i(c)^2\Bigr),\qquad
 m\max_{c\in G}\nu_i(c)\le m\nu_i(0)+h-1,\\
 s\le t+\binom h2+m\sum_i(1-\nu_i(0))\le t+3\binom h2+\frac{2B}m,
\end{gather*}
giving \(-t/6-B/(3m)\le-s/6+O(h^2)\). For each row type, \(\prod_u\nu_i(f_{iu})\) sums to at most~\(1\), with at most \(\binom bh q^{\binom h2}(m+1)^{(q-1)h}\) choices for \(\mathcal H\), internal labels, and types. Since \(\varepsilon m+4\tau t<s/48\), it remains to bound the other terms in the exponent, including the cost of summing over~\(h\):
\[
 O_q\bigl(h^2+(h/b)t+h\sqrt{mh+2t}+(h+1)\log(b+1)\bigr)
 \ll_{q,\tau,M} s\bigl(\sqrt{\rho_0}+b^{-1}\log(b+1)\bigr).
\]
Choosing \(\rho_0\) small and \(b_0\) large bounds this by \(s/48\), so \(L_b(s)\ll_q e^{-s/8}\). Since \(C_q/M<1/16\) and \((b/n)^2\le M^2\min\{1,(s/n)^2\}\),~\eqref{eq:placements} gives the lemma with \(c=1/16\).
\end{proof}


\begin{thebibliography}{ALLM13}\footnotesize\hyphenpenalty=50\setlength{\itemsep}{0pt}\setlength{\parskip}{0pt}
\bibitem[ALLM13]{ALLM} L. Aronshtam, N. Linial, T. \L uczak and R. Meshulam, Collapsibility and vanishing of top homology in random simplicial complexes, Discrete Comput. Geom. \textbf{49} (2013), 317--334.
\bibitem[Cha82]{Chaiken} S. Chaiken, A combinatorial proof of the all minors matrix tree theorem, SIAM J. Algebraic Discrete Methods \textbf{3} (1982), 319--329.
\bibitem[CL84]{CL} H. Cohen and H. W. Lenstra, Jr., Heuristics on class groups of number fields, in \emph{Number Theory, Noordwijkerhout 1983}, Lecture Notes in Math. \textbf{1068}, Springer, 1984, 33--62.
\bibitem[Jan13]{Janson} S. Janson, Graphons, cut norm and distance, couplings and rearrangements, New York J. Math. Monographs \textbf{4} (2013), 1--76.
\bibitem[JLY26]{JLY} J. Jung, J. Lee and M. Yu, Sharp threshold for universality of cokernels of classical random matrix models over the \(p\)-adic integers, preprint, \href{https://arxiv.org/abs/2603.12879}{arXiv:2603.12879}.
\bibitem[Kal83]{Kalai} G. Kalai, Enumeration of \(\Q\)-acyclic simplicial complexes, Israel J. Math. \textbf{45} (1983), 337--351.
\bibitem[KLNP20]{KLNP} M. Kahle, F. H. Lutz, A. Newman and K. Parsons, Cohen\nd Lenstra heuristics for torsion in homology of random complexes, Exp. Math. \textbf{29} (2020), 347--359.
\bibitem[KLY26]{KLY} D. Y. Kang, J. Lee and M. Yu, Random \(p\)-adic matrices with fixed zero entries and the Cohen\nd Lenstra distribution, Selecta Math. (N.S.) \textbf{32} (2026), no.~4, Paper No.~72.
\bibitem[KN22]{KN} M. Kahle and A. Newman, Topology and geometry of random \(2\)\nobreakdash-dimensional hypertrees, Discrete Comput. Geom. \textbf{67} (2022), 1229--1244.
\bibitem[KW91]{KW} D. J. Kleitman and D. B. West, Spanning trees with many leaves, SIAM J. Discrete Math. \textbf{4} (1991), 99--106.
\bibitem[LY25]{LY} J. Lee and M. Yu, Distribution of the cokernels of determinantal row-sparse matrices, Israel J. Math., to appear (\href{https://arxiv.org/abs/2505.11700}{arXiv:2505.11700}).
\bibitem[Lyo09]{Lyons} R. Lyons, Random complexes and \(\ell^2\)-Betti numbers, J. Topol. Anal. \textbf{1} (2009), 153--175.
\bibitem[MW09]{MW} R. Meshulam and N. Wallach, Homological connectivity of random \(k\)-dimensional complexes, Random Structures Algorithms \textbf{34} (2009), 408--417.
\bibitem[Mes24]{Mexpand} A. M\'esz\'aros, Coboundary expansion for the union of determinantal hypertrees, Random Structures Algorithms \textbf{65} (2024), 896--914.
\bibitem[Mes25a]{Mmodel} A. M\'esz\'aros, Cohen\nd Lenstra distribution for sparse matrices with determinantal biasing, Int. Math. Res. Not. IMRN \textbf{2025} (2025), no.~3, rnae292 (\href{https://arxiv.org/abs/2307.04741v2}{arXiv:2307.04741v2}).
\bibitem[Mes25b]{Mgraph} A. M\'esz\'aros, Using dense graph limit theory to count cocycles of random simplicial complexes, preprint, \href{https://arxiv.org/abs/2509.06559}{\mbox{arXiv:2509.06559}}.
\bibitem[Mes25c]{Mbound} A. M\'esz\'aros, Bounds on the mod \(2\) homology of random \(2\)-dimensional determinantal hypertrees, Combinatorica \textbf{45} (2025), \href{https://doi.org/10.1007/s00493-025-00142-6}{article~17}.
\bibitem[Mes26a]{Msmall} A. M\'esz\'aros, Cocycles of determinantal hypertrees with small support, preprint, \href{https://arxiv.org/abs/2608.22255}{arXiv:2608.22255}.
\bibitem[Mes26b]{M2} A. M\'esz\'aros, The \(2\)-torsion of determinantal hypertrees is not Cohen\nd Lenstra, Israel J. Math. \textbf{274} (2026), 421--439.
\bibitem[NW22]{NW} H. H. Nguyen and M. M. Wood, Random integral matrices: universality of surjectivity and the cokernel, Invent. Math. \textbf{228} (2022), 1--76.
\bibitem[Woo19]{Wood} M. M. Wood, Random integral matrices and the \mbox{Cohen\nd Lenstra} heuristics, Amer. J. Math. \textbf{141} (2019), 383--398.
\end{thebibliography}
\end{document}